\documentclass[11pt]{article}
\usepackage[letterpaper,hmargin=1.12in,top=0.98in,bottom=1.02in]{geometry}
\usepackage{amsmath,amssymb,amsthm,booktabs,array}
\usepackage[hidelinks]{hyperref}
\hypersetup{pdftitle={Iterated block sorting and a maximum over primes},pdfauthor={Islam Mederov}}
\allowdisplaybreaks[1]
\newtheorem{theorem}{Theorem}[section]
\newtheorem{lemma}[theorem]{Lemma}
\newtheorem{proposition}[theorem]{Proposition}
\newtheorem{corollary}[theorem]{Corollary}
\newcommand{\pos}[1]{(#1)_+}

\newcommand{\C}{C_B}
\newcommand{\pt}{p_{n-1}}
\title{Iterated block sorting and a maximum over primes}
\author{Islam Mederov}
\date{}
\begin{document}
\maketitle
\begin{abstract}
We start with the positive integers in increasing order. At stage \(t\ge2\)
we fix the first \(t\) entries and sort each remaining block of length \(t\)
in decreasing order if \(t\) is prime and in increasing order otherwise.
Let \(b(j)\) be the eventual value at position \(j\), and let \(p_i\) be the \(i\)-th prime.
We prove Mikhail Kurkov's conjecture that
\(b(p_{n-1}+1)=\max_{1\le i\le n}p_i(n+1-i)\) for every \(n\ge2\) except
\(n=5\), when \(b(8)=16\) and the maximum is \(15\).
David Wasserman used this same maximum to give a lower bound in the problem
of Erd\H{o}s, Freud and Hegyv\'ari on least common multiples of adjacent
terms in a permutation. We prove the sorting identity by counting entries
at most a given threshold and checking a finite range of indices. We also formalize
the identity in Lean. Each \(b(p+1)\) with \(p\) prime is a strict record, and the
running maximum through position \(x\) is asymptotic to \(x^2/(4\log x)\).
\end{abstract}

\section{Introduction}
Let \(p_i\) be the \(i\)-th prime, with \(p_1=2\). In 2002 David Wasserman
recorded the sequence A073818 in the On-Line Encyclopedia of Integer
Sequences~\cite{oeis}. Its \(n\)-th term is
\begin{equation}\label{eq:A}
 A_n=\max_{1\le i\le n}p_i(n+1-i).
\end{equation}
This maximum appears in a problem studied by Erd\H{o}s, Freud and Hegyv\'ari.
Among all permutations \(\sigma\) of \(1,\ldots,N\), how small can the
largest least common multiple of two neighboring entries be? For \(N\ge2\)
write this minimum as
\[
 L(N)=\min_{\sigma\in S_N}\max_{1\le j<N}
             \operatorname{lcm}\bigl(\sigma(j),\sigma(j+1)\bigr).
\]
In 1983 they proved that \(L(N)\sim N^2/(4\log N)\)~\cite[Theorem~1]{efh}.
Writing \(\pi(N)\) for the number of primes at most \(N\), Wasserman
observed that \(L(N)\ge A_{\pi(N)}\) for \(N\ge4\), with equality for
\(19\le N\le70\)~\cite{wasserman-bound}.

Mikhail Kurkov conjectured that the same numbers \(A_n\) occur at positions
one past a prime in an iterated block sort. He specified both the sorting
rule and the exceptional index in his
\href{https://oeis.org/history?seq=A073818&start=9}{OEIS comment of 11 May 2022}~\cite{kurkov}.
Write \(s_1(j)=j\) for \(j\ge1\). Given \(s_{t-1}\),
form \(s_t\), for \(t=2,3,\ldots\), by fixing positions \(1,\ldots,t\) and
sorting the entries in each of the blocks
\[
  qt+1,\;qt+2,\;\ldots,\;(q+1)t \qquad(q=1,2,\ldots).
\]
The order within a block is decreasing when \(t\) is prime and increasing
when \(t\) is composite. Each position \(j\) is fixed at every stage \(t\ge j\).
We write \(b(j)=s_j(j)\) for its eventual value.

\begin{theorem}[Kurkov's conjecture]\label{th:main}
For every \(n\ge2\) with \(n\ne5\),
\[
                 b(\pt+1)= A_n .
\]
The exceptional values are \(b(8)=16\) and \(A_5=15\).
\end{theorem}

For example, the first block sorted at stage \(5\) consists of positions
\(6,\ldots,10\). Its largest entry goes to position \(6\) and stays there.
Formula \eqref{eq:A} predicts it by taking the maximum of \(8,9,10,7\).
The first few comparisons, with positions numbered from one, are
\[
\begin{array}{c|rrrrrrrr}
 n&2&3&4&5&6&7&8&9\\ \hline
 p_{n-1}+1&3&4&6&8&12&14&18&20\\
 A_n&4&6&10&15&22&33&44&55\\
 b(p_{n-1}+1)&4&6&10&16&22&33&44&55
\end{array}
\]
For \(N\ge4\), put \(k=\pi(N)\). Whenever \(k\ne5\), Theorem~\ref{th:main}
identifies Wasserman's lower bound \(A_k\) for \(L(N)\) with the stabilized
entry \(b(p_{k-1}+1)\). For instance, \(k=8\) when \(N=19\), and the bound
is sharp. Here \(A_8=11\cdot4=44\), so \(L(19)=b(18)=44\).

KoaOkano previously checked the comparison through \(n=350\)
\cite{notes}. To see where the product in \eqref{eq:A} comes from, suppose
that all entries of the first two blocks at stage \(p_{n-1}\) are at most \(B\).
Trace this prefix backwards. Each time it includes the first entry of a
decreasing block, it forces the whole block to consist of entries at most \(B\).
We gain one block at each prime stage. By stage \(p_i\), for \(i<n\), this
forces \(n+1-i\) blocks of length \(p_i\). Their \(p_i(n+1-i)\) distinct entries
must fit in \(\{1,\ldots,B\}\). To turn this bound into an exact value we
test two prefixes at the consecutive thresholds \(A_n\) and \(A_n-1\).
Section~\ref{sec:finite} specifies the finite part
of this argument in integer arithmetic. Corollary~\ref{cor:growth} shows that
the running maximum of the first \(N\) stabilized entries has the same
asymptotic growth \(N^2/(4\log N)\) as \(L(N)\).

\section{Counting at block boundaries}
Throughout the counting argument, the threshold \(B\) and the target count
\(a\) are nonnegative integers, and the block count \(q\) is a positive integer.
Let \(F_B(t,x)\) count the entries at most \(B\) among the first \(x\)
terms of \(s_t\). Put
\[
              \C(t,q)=F_B(t,qt),\qquad \C(1,q)=\min(B,q).
\]
A whole block retains its multiset under sorting, including the first block,
which is fixed. In particular \(\C(t,q)=F_B(t-1,qt)\) for \(t\ge2\).
Every row contains distinct positive integers, so
\begin{equation}\label{eq:trivial}
             0\le \C(t,q)\le\min(B,qt).
\end{equation}
We use \(z_+=\max(0,z)\).

\begin{lemma}[Partial block]\label{lem:cut}
Suppose \(q(t+1)=kt+r\), where \(q,k\ge1\) and \(0\le r<t\). If
\(L=\C(t,k)\) and \(R=\C(t,k+1)\), then
\begin{equation}\label{eq:cut}
\C(t+1,q)=
\begin{cases}
  \max\{L,R-(t-r)\},&t\ \text{prime},\\
  \min\{L+r,R\},&t\ \text{nonprime}.
\end{cases}
\end{equation}
This holds also for \(t=1\).
\end{lemma}
\begin{proof}
Stage \(t+1\) preserves the count at \(q(t+1)\). At stage \(t\), the
block after position \(kt\) contains \(R-L\) entries at most \(B\).
Its first \(r\) positions therefore contain \(\min(r,R-L)\) of them in
increasing order and \(\max(0,R-L-(t-r))\) in decreasing order. Add \(L\).
For \(t=1\) both sides are the counts in the initial row.
\end{proof}

Call a prefix \emph{full at \(B\)} if all of its entries are at most \(B\).
If the first entry of a decreasing block is at most \(B\), the entire block
is full at \(B\). Tracing this observation through earlier prime stages
introduces a factor equal to a difference of prime counts. Here \(\pi(x)\)
counts the primes at most \(x\).

\begin{lemma}[Backward bound]\label{lem:back}
If \(\C(s,q)=qs\), then for every \(1\le t\le s\),
\begin{equation}\label{eq:back}
                 t\{q+\pi(s-1)-\pi(t-1)\}\le B .
\end{equation}
\end{lemma}
\begin{proof}
Consider a full prefix of length \(q(u+1)\) at stage \(u+1\).
It is full at stage \(u\) as well, since it is a union of whole blocks
of length \(u+1\). It contains positions \(1,\ldots,qu+1\).
When \(u\) is prime the block starting at \(qu+1\) is decreasing, so the
first \((q+1)u\) entries are full. At a nonprime \(u\) the first \(qu\)
entries suffice. Iterating from \(s\) down to \(t\) increases the block
count once for each prime in \([t,s-1]\). The resulting prefix contains that
many blocks of distinct integers in \([1,B]\), giving \eqref{eq:back}.
\end{proof}

\begin{corollary}[Other choices of decreasing stages]\label{cor:schedule}
Let \(\mathcal D\subseteq\{2,3,\ldots\}\). Run the same block process with
decreasing order precisely at stages in \(\mathcal D\), and write
\(s^{\mathcal D}_s(j)\) for its row at stage \(s\). For all \(s,q\ge1\),
\[
 \max_{j\le qs,\ j\ge1}s^{\mathcal D}_s(j)
 \ \ge\ \max_{1\le t\le s}t\bigl(q+|\mathcal D\cap[t,s-1]|\bigr).
\]
The maximum on the right can be restricted to \(t=s\) and to
\(t\in\mathcal D\cap[1,s-1]\).
\end{corollary}
\begin{proof}
Use the maximum on the left as the threshold. In the proof of
Lemma~\ref{lem:back}, the block count grows by one at each decreasing stage.
This proves the inequality for every \(t\). If \(t<s\) is outside
\(\mathcal D\), increasing it to \(t+1\) preserves the cardinality while
strictly increasing the product.
\end{proof}

\begin{proposition}[Two threshold tests]\label{prop:peak}
Let \(p=p_{n-1}\), \(n\ge2\), and \(A=A_n\). The two tests
\begin{equation}\label{eq:tests}
           C_A(p,2)=2p,\qquad C_{A-1}(p,1)=p
\end{equation}
imply \(b(p+1)=A\).
\end{proposition}
\begin{proof}
First suppose the first \(2p\) entries at stage \(p\) are full at any threshold
\(B\). For \(i\le n-1\), apply \eqref{eq:back} with \(s=p,q=2,t=p_i\).
The number of blocks is \(2+(n-2)-(i-1)=n+1-i\). For the remaining
index \(i=n\), Bertrand's postulate gives \(p_n\le2p\le B\).
Taking the maximum proves \(A\le B\).

At stage \(p\), position \(p+1\) is the head of a decreasing block, and
its value already equals \(b(p+1)\). The first test gives \(b(p+1)\le A\).
If it were at most \(A-1\), its entire block would be full at \(A-1\).
The second test supplies the first block. The preceding paragraph with
\(B=A-1\) gives a contradiction.
\end{proof}

\section{Lower bounds for the threshold counts}\label{sec:rank}
We now fix \(B\). At the boundary \(x=q(t+1)\) a target count \(a\) has
two nonnegative margins, \(B-a\) and \(x-a\). Call an integer \(e\ge0\)
\emph{admissible at \((t,q)\)} if
\begin{equation}\label{eq:good}
 0\le a\le\min(B,x),\quad (B-a)+(x-a)\ge e
       \quad\Longrightarrow\quad a\le \C(t+1,q)
\end{equation}
for every \(a\) and every \(B\). The initial value \(e=0\) is admissible
at \((0,q)\).

\begin{lemma}[Transfer of margins]\label{lem:transfer}
Write \(x=kt+r\) as in Lemma~\ref{lem:cut}.
Let \(e_0,e_1\) be admissible at \((t-1,k),(t-1,k+1)\), respectively.
An admissible value at \((t,q)\) is
\begin{equation}\label{eq:e}
\begin{cases}
 e_0,&r=0,\\
 \max\{t-1,e_0+r,e_1+t-r\},&r>0,\ t\ \text{prime},\\
 \max\{0,e_0-r,e_1-(t-r)\},&r>0,\ t\ \text{composite}.
\end{cases}
\end{equation}
In particular \(K(t)=\sum_{p\le t,\ p\ {\rm prime}}(p-1)\) is admissible
at every \((t,q)\) with \(q\ge1\).
\end{lemma}
\begin{proof}
Write \(M=(B-a)+(x-a)\). At an exact boundary the count is \(L\)
in \eqref{eq:cut}. In the decreasing case with \(r>0\), if \(a\le kt\)
use target \(a\) on the left. Its margin is \(M-r\ge e_0\).
If \(a>kt\), then \(x-a\le r-1\). The inequality \(M\ge t-1\) implies
\(a+t-r\le B\). This target fits on the right, with margin
\(M-(t-r)\ge e_1\), and gives \(R-(t-r)\ge a\).
In the increasing case both terms of the minimum must suffice. The left
term is automatic if \(a\le r\), and otherwise target \(a-r\) has margin
\(M+r\). On the right target \(a\) has margin \(M+t-r\).
These are the bounds in \eqref{eq:e}. Finally \(K\) increases by \(t-1\)
at a prime step and stays constant otherwise. Induction in \eqref{eq:e}
proves admissibility of \(K(t)\) because increasing an admissible bound
preserves implication \eqref{eq:good}.
\end{proof}

\paragraph{The reserve at a block boundary.}
To prove that a prefix of length \(q(t+1)\) contains at least \(a\) entries
at most \(B\), we may allow up to \(b=q(t+1)-a\) entries above \(B\).
The final tests ask for a whole prefix, so they start with \(b=0\).
As we trace a test backwards, let \(Q_t\) count the initial blocks requested
by the test plus one for each prime stage already crossed. We allow \(b=0\)
when \(q\le Q_t\). To see how much room is available once \(q>Q_t\), consider
the first test in \eqref{eq:tests} at \(n=15\).

Here \(p_{14}=43\), \(B=A_{15}=174\), and we need all \(86\) entries in the
first two blocks, so \(Q_{42}=2\). At the composite stage \(42\), the cut at \(86=2\cdot42+2\)
is two places into the third block. Equation~\eqref{eq:cut} gives
\[
 C_{174}(43,2)=\min\{C_{174}(42,2)+2,\ C_{174}(42,3)\}.
\]
The left term requires all \(84\) entries of the shorter prefix to be at most
\(174\). The right term requires \(86\) such entries among \(126\), leaving
an allowance of \(40\).
On this right branch we have three blocks and \(Q_{41}=2\). The next
backwards step crosses the prime \(41\). We can use the left term of the
maximum in \eqref{eq:cut} by asking for the same \(86\) small entries among
\(3\cdot41=123\). This spends three units of the allowance, leaving \(37\),
and \(Q_{40}=3\) now covers all three blocks.

In general, at an interior step \(2q\le t\) there are \(h=t+1-q\) positions
from the cut \(q(t+1)\) through the next boundary \((q+1)t\), counting both
endpoints. Let \(e=(q-Q_t)_+\) be the number of blocks beyond \(Q_t\).
Suppose we require \(h\) spare positions for each of those blocks. At a
composite stage the longer prefix gains \(h-1\) positions with the target \(a\)
fixed. It has at most \(e+1\) excess blocks, and at its new state \((t-1,q+1)\)
the corresponding width is \(h-2\). The allowance therefore suffices since
\(eh+(h-1)\ge(e+1)(h-2)\). At a prime stage the shorter prefix spends \(q\)
positions. If \(e>0\), the increase in \(Q_t\) removes one excess block, and
its \(h\ge q+1\) positions cover that cost. Accordingly we require
\(b\ge H(t,q,Q)\), or equivalently \(a\le N(t,q,Q)\), where
\[
 H(t,q,Q)=\pos{q-Q}(t+1-q),\qquad
 N(t,q,Q)=q(t+1)-H(t,q,Q),\qquad 1\le q\le t+1.
\]
On the right branch above, \(H(41,3,2)=(3-2)(42-3)=39\le40\).
After the prime step \(H(40,3,3)=0\).
At a fixed \(t,Q\), \(N\) increases weakly with \(q\), as is seen from
\(N=\min(q,Q)(t+1)+\pos{q-Q}q\). In the next lemma we call a pair
\((t,q)\) a \emph{boundary case} if \(t<2q\le t+3\). There are at most two
possible \(q\)'s for each \(t\).

\begin{lemma}[Induction on stages]\label{lem:ind}
Take \(S\ge T\ge0\) and nonnegative integers \(Q_t\), \(T\le t\le S\),
such that for \(T<t\le S\)
\[
 Q_{t-1}=Q_t+\mathbf1_{\{t\ {\rm prime}\}},\qquad
                  (Q_t+1)t\le B\quad\text{if \(t\) is prime}.
\]
Suppose \(a+b=q(t+1)\), \(0\le a\le B\), \(q\ge1\),
\(2q\le t+3\), and \(b\ge H(t,q,Q_t)\). To prove \(a\le\C(t+1,q)\)
for all such states, it suffices to prove it at the boundary cases and at
\(t=T\). At \(t=0\) it already holds.
\end{lemma}
\begin{proof}
Induct on \(t\). For \(t>T\) with \(2q\le t\), the division in
\eqref{eq:cut} reads \(q(t+1)=qt+q\). Set \(Q=Q_t\).
The table gives the block count \(q'\), target \(a'\), and allowance \(b'\)
required at time \(t-1\) for each term of \eqref{eq:cut}.
\[
\begin{array}{lll}
\toprule
\text{step}&\text{condition}&(q',a',b')\\
\midrule
\text{increasing, left} & a>q &(q,a-q,b)\\
\text{increasing, right}&\text{all} &(q+1,a,b+t-q)\\
\text{decreasing, left} &b\ge q &(q,a,b-q)\\
\text{decreasing, right}&b<q &(q+1,a+t-q,b)\\
\bottomrule
\end{array}
\]
For an increasing step the left bound is automatic when \(a\le q\).
Both children satisfy the reserve condition since
\(H(t-1,q,Q)\le H(t,q,Q)\) and
\(H(t-1,q+1,Q)\le H(t,q,Q)+t-q\).
For a decreasing step \(Q_{t-1}=Q+1\).
In the left case the new reserve vanishes if \(q\le Q+1\).
For \(q>Q+1\) we have \(H(t-1,q,Q+1)+q\le H(t,q,Q)\), using \(2q\le t\).
In the right case \(b<q\) forces \(q\le Q\), since a positive reserve
would be at least \(t+1-q>q\). Hence \(a+t-q\le(q+1)t\le B\), and
\(H(t-1,q+1,Q+1)\le H(t,q,Q)\). Each row has \(a'+b'=q't\) and
\(2q'\le(t-1)+3\). Applying induction and then \eqref{eq:cut} gives the
claim. The initial assertion follows from \(\C(1,q)=\min(B,q)\).
\end{proof}

\section{Arithmetic sufficient for the two tests}\label{sec:large}
In Lemma~\ref{lem:ind} take \(p=p_{n-1}\) and \(S=p-1\). For \(d\in\{0,1\}\)
the test at threshold \(B=A_n-d\) starts with \(2-d\) blocks. Moving
backwards from \(S\) to \(t\) crosses \(\pi(S)-\pi(t)\) prime stages, so
\[
           Q_t=(2-d)+\pi(S)-\pi(t)=n-d-\pi(t).
\]
Here \(\pi(S)=n-2\). At any prime \(t\le S\), the choice \(i=\pi(t)\) in \eqref{eq:A}
gives \(t(n+1-\pi(t))\le A_n\), hence \(t(Q_t+1)\le B\).
Start the induction at time \(S\) with \(q=2-d\), \(a=qp\), \(b=0\).
Here \(Q_S=q\), \(2q\le S+3\), and \(a\le B\) because \(A_n\ge2p\).
Thus the two conclusions of Lemma~\ref{lem:ind} at this starting state are
exactly \eqref{eq:tests}.

\begin{proposition}[A cutoff test]\label{prop:cutoff}
For some \(3\le T\le S\), suppose that
\begin{align}
 K(t)&\le H(t,q,n-\pi(t))
       &&(T\le t\le S,\quad t<2q\le t+3),\label{eq:exit}\\
 N(T,\lfloor T/2\rfloor,n-\pi(T))+K(T)&< A_n .&&\label{eq:T}
\end{align}
Then both tests \eqref{eq:tests} hold.
\end{proposition}
\begin{proof}
Replacing \(n-\pi(t)\) by \(Q_t\) can only increase \(H\).
At a boundary case \eqref{eq:exit} gives \(K(t)\le b\), so
Lemma~\ref{lem:transfer} applies. At time \(T\) with \(2q\le T\) we have
\(a\le N(T,q,Q_T)\le N(T,\lfloor T/2\rfloor,n-\pi(T))\).
The strict integer inequality \eqref{eq:T} gives \(a+K(T)\le A_n-1\le B\).
Lemma~\ref{lem:transfer} applies again, now using the margin \(B-a\).
Lemma~\ref{lem:ind} and the preceding choice of starting state finish the proof.
\end{proof}

We use the elementary consequence
\begin{equation}\label{eq:density}
                     12\pi(t)\le t\qquad (t\ge10^6).
\end{equation}
For a short derivation, Dusart's Theorem~6.9 \cite{dusart} gives
\(\pi(t)\le(t/\log t)(1+1.2762/\log t)\) for \(t>1\).
Since \(\log(10^6)>13.8\), this proves \eqref{eq:density}.
The Lean proof establishes \eqref{eq:density} internally by a finite sieve
and an induction using a middle binomial coefficient \cite{formal}.

\begin{lemma}\label{lem:easyexit}
Suppose \(2n+2\pi(t)\le t\) and \(\pi(t)\le n\). Then
\(K(t)\le H(t,q,n-\pi(t))\) for the boundary cases and also for
\(q=\lfloor t/2\rfloor\) when \(t\ge2\).
\end{lemma}
\begin{proof}
For these \(q\), \(q\ge\lfloor t/2\rfloor\ge n+\pi(t)\) and
\(2(t+1-q)\ge t-1\). Their product gives
\(H(t,q,n-\pi(t))\ge (t-1)\pi(t)\ge K(t)\).
\end{proof}

\begin{proposition}\label{prop:infinite}
For \(n\ge10^6\), the cutoff \(T=\lceil12n/5\rceil\) satisfies
Proposition~\ref{prop:cutoff}.
\end{proposition}
\begin{proof}
Whenever \(12j>10^6\), \eqref{eq:density} at \(10^6\) gives
\(p_j>10^6\), and hence \(p_j\ge12j\). In particular
\(T\le12(n-1)-1\le S\). For all \(T\le t\le S\),
\eqref{eq:density} gives \(2n+2\pi(t)\le 2n+t/6\le t\).
Lemma~\ref{lem:easyexit} proves \eqref{eq:exit}. At time \(T\) the same
lemma gives, with \(h=\lfloor T/2\rfloor\),
\[
           N(T,h,n-\pi(T))+K(T)\le h(T+1).
\]
Let \(m=\lfloor n/2\rfloor\). For both parities of \(n\),
\[
 A_n\ge p_m(n+1-m)\ge12m(n+1-m)\ge3n^2.
\]
On the other hand \(7(T+1)\le17n\) and \(17^2<6\cdot7^2\), so
\(h(T+1)\le(T+1)^2/2<3n^2\). This proves the strict cutoff inequality.
\end{proof}

\section{The finite computation}\label{sec:finite}
We give the finite inequalities explicitly. The accompanying program
\texttt{check\_finite.cpp} \cite{companion} implements the three checks below
with integer arithmetic. The Lean proof follows an independent route for these
ranges, using compressed certificates and proving their coverage inside Lean.
The two implementations share the threshold recurrence and the induction
lemma, but use different ways of checking the finite inequalities.

\subsection{Direct sorting through \texorpdfstring{\(n=13\)}{n = 13}}
To recover position \(m\), let \(L=m\) and work backwards through
\(t=m-1,\ldots,2\). If \(L>t\), a sufficient prefix before step \(t\) has
length \(t\lceil L/t\rceil\), since this rounds the last touched block up
to its right end. Otherwise \(L\) entries suffice. Starting with the required
prefix of \(1,2,\ldots\), sort forwards, truncating to the stored output
length at each step. For \(2\le n\le13\) this gives
\(b(p_{n-1}+1)=A_n\) at every index except \(5\), with the values in
Theorem~\ref{th:main} at that index. Both the stabilization rule and
the sorting directions are used in this small check.

\subsection{Checking every boundary case for \texorpdfstring{\(14\le n\le1563\)}{n from 14 to 1563}}
Here we apply Lemma~\ref{lem:ind} all the way to \(T=0\).
The largest required stage is \(J=p_{1562}-1=13126\).
Compute bounds \(E(t,q)\) by \eqref{eq:e} for \(1\le t\le J\)
and \(1\le q\le J+3\), starting with \(E(0,q)=0\).
Whenever a child lies outside this stored width, use the admissible value
\(K(t-1)\). Take the minimum of the bound obtained from \eqref{eq:e} and
\(K(t)\). Both bounds are admissible, so their smaller value is admissible.
Only the preceding row and the two boundary-case values for each stage
need to be retained.

For each \(n\) in this range, each \(1\le t<p_{n-1}\), and each
\(d\in\{0,1\}\), take the two choices
\[
      q=\lfloor t/2\rfloor+1,\qquad q=\lfloor(t+1)/2\rfloor+1 .
\]
They exhaust \(t<2q\le t+3\). Put \(x=q(t+1)\), \(Q=n-d-\pi(t)\) and
\(B=A_n-d\). The largest admissible target for Lemma~\ref{lem:ind}
at this exit is
\[
       a_*=\min\{B,x-H(t,q,Q)\}.
\]
For every such tuple the finite verifier checks
\begin{equation}\label{eq:checkE}
                  E(t,q)\le B+x-2a_* .
\end{equation}
For any smaller target the right-hand side increases, so \eqref{eq:good}
closes each boundary case. The finite computation of \eqref{eq:checkE},
together with the induction, proves \eqref{eq:tests} throughout this range.

\subsection{A suffix of safe stages for \texorpdfstring{\(1564\le n<10^6\)}{n from 1564 to 999999}}
In this range we use Proposition~\ref{prop:cutoff}. Set \(U=2400000\).
For \(t\ge U\) with \(t\le S\), inequality \eqref{eq:density} already
gives \(2n+2\pi(t)\le t\). It therefore suffices to find a contiguous
suffix of the stages \(3,\ldots,U\) on which \eqref{eq:exit} holds.
At a fixed \(t\) and boundary-case \(q\), put \(h=t+1-q>0\). Since
\(K(t)>0\), the exit inequality for \(t\le S\) is equivalent to
\[
          n\le q+\pi(t)-\left\lceil K(t)/h\right\rceil .
\]
Let \(u(t)\) be the smaller of these bounds for the two choices of \(q\).
We compute this integer throughout the grid and use the implication for
stages \(t\le S\), where \(n-\pi(t)\ge0\).
The cutoff used by the verifier is
\begin{equation}\label{eq:Tn}
      T(n)=\max\bigl(\{3\}\cup\{t+1:3\le t\le U,\ u(t)<n\}\bigr).
\end{equation}
Thus every \(t\ge T(n)\) up to \(U\) passes the test by construction.
An integer sieve gives \(\pi(t)\), \(K(t)\) and the indexed primes.
For every \(1564\le n<10^6\) the computed integers satisfied
\begin{align}
 T(n)&\le U,\qquad \pi(T(n))\le n-2,\label{eq:middletime}\\
 N(T,h,n-\pi(T))+K(T)&<p_{\lfloor n/2\rfloor}
                   (n+1-\lfloor n/2\rfloor),\qquad h=\lfloor T/2\rfloor .
 \label{eq:middlevalue}
\end{align}
The first line implies \(T\le S\). The right-hand side in
\eqref{eq:middlevalue} is a candidate in \eqref{eq:A}. The two end indices give
\[
\begin{array}{r|r|r|r}
 n&T(n)& N(T,h,n-\pi(T))+K(T)&p_{\lfloor n/2\rfloor}(n+1-\lfloor n/2\rfloor)\\ \hline
 1\,564&3\,057&4\,673\,661&4\,683\,123\\
 999\,999&1\,987\,988&1\,976\,049\,058\,529&3\,684\,378\,868\,743
\end{array}
\]

Here is a compact way to reproduce \eqref{eq:Tn}. Keep an array \(D\) of
zeros indexed by the integers \(1564,\ldots,999999\). For \(t=3,\ldots,U\)
let \(j=\max(1564,u(t)+1)\). Whenever \(j<10^6\), set \(D_j=t\).
As \(t\) increases these assignments retain the last failing stage at each
first failing index. Initialize \(T=3\), then traverse \(n\) in increasing
order, setting \(T=\max(T,D_n+1)\) before testing \eqref{eq:middletime}
and \eqref{eq:middlevalue}. This replaces a nested loop over nearly a
million indices and their possible cutoffs by two linear passes.
The sieve in the supplied implementation goes to \(8\,000\,000\) and
checks that it contains at least \(500\,000\) primes. Its largest displayed
products are formed in signed 64-bit arithmetic. Throughout this computation
\(q\le1\,200\,002\), \(t\le2\,400\,000\), and \(p_{\lfloor n/2\rfloor}\le
8\,000\,000\), so the products and sums fit in that representation.

\begin{proof}[Completion of the proof of Theorem~\ref{th:main}]
Direct sorting covers \(2\le n\le13\), including the exception.
For \(14\le n\le1563\), use \eqref{eq:checkE} in Lemma~\ref{lem:ind}.
For \(1564\le n<10^6\), \eqref{eq:middletime} and \eqref{eq:middlevalue}
supply Proposition~\ref{prop:cutoff}. Proposition~\ref{prop:infinite}
covers all \(n\ge10^6\). In the last three ranges Proposition~\ref{prop:peak}
identifies the stabilized entry.
\end{proof}

\section{Record positions and the running maximum}\label{sec:growth}
Write \(M(x)=\max_{1\le j\le x} b(j)\) for integers \(x\ge1\).
For each prime \(p\), the proof also bounds every entry preceding \(b(p+1)\).

\begin{proposition}\label{prop:record}
For every prime \(p\), one has \(M(p)<b(p+1)=M(p+1)\).
\end{proposition}
\begin{proof}
Write \(p=p_{n-1}\). For \(n\ge14\), the second test in \eqref{eq:tests}
gives \(s_p(j)\le A_n-1\) for \(1\le j\le p\). Each of these positions
is frozen by stage \(p\), whereas \(b(p+1)=A_n\). For \(2\le n\le13\)
the direct sorting procedure in Section~\ref{sec:finite} compares position
\(p+1\) with all positions \(1,\ldots,p\). Each comparison is strict,
including the exceptional position \(8\).
\end{proof}

The arithmetic description lets us locate the index responsible for the
largest product asymptotically. All logarithms are natural.
\begin{corollary}\label{cor:growth}
If \(i_n\) is any index attaining \(A_n\), then
\[
        \frac{i_n}{n}\longrightarrow\frac12,\qquad
        A_n\sim \tfrac14 n^2\log n .
\]
Consequently \(b(p+1)\sim p^2/(4\log p)\) as \(p\) tends to infinity
through the primes, and \(M(x)\sim x^2/(4\log x)\) through all positive
integer positions.
\end{corollary}
\begin{proof}
Use the prime number theorem in the form \(p_i\sim i\log i\).
If \(i/n\to x>0\), then
\[
    \frac{p_i(n+1-i)}{n^2\log n}\longrightarrow x(1-x).
\]
When \(i/n\to0\), the same expression tends to zero. Indeed, for every fixed
\(\epsilon>0\), eventually \(p_i\le p_{\lceil\epsilon n\rceil}\), and
one can then let \(\epsilon\) decrease to zero. Choosing
\(i=\lfloor n/2\rfloor\) gives a limiting lower bound \(1/4\).
Along any convergent subsequence of \(i_n/n\), its limit \(x\) must
therefore satisfy \(x(1-x)\ge1/4\). The unique possibility is \(x=1/2\),
giving the first two conclusions. Finally write \(n=\pi(p)+1\). Then
\(n\sim p/\log p\), \(\log n\sim\log p\), and Theorem~\ref{th:main}
gives the assertion along the primes.

For general \(x\), choose consecutive primes \(p_k,p_{k+1}\) with
\(p_k+1\le x<p_{k+1}+1\). By Proposition~\ref{prop:record},
\[
              b(p_k+1)\le M(x)\le b(p_{k+1}+1).
\]
The prime number theorem also gives \(p_{k+1}/p_k\to1\), so both outer
expressions are asymptotic to \(x^2/(4\log x)\). This yields the stated
growth law even at positions where the individual value \(b(x)\) is unknown.
\end{proof}

\paragraph{Formal verification and credits.}
The Lean 4 proof \cite{formal} checks the exact statement contributed by
Dugongue \cite{statement}. The latter uses zero-based sequence indices internally,
so position \(m\) is stored at \(m-1\). The companion audit proves stabilization
at each positive position and restates the final theorem with its maximum
and prime index unfolded. It checks both exceptional values and proves the
strict-record inequality directly from the formal proof for \(n\ge14\).
The finite verifier in Section~\ref{sec:finite} and
the analytical deduction in Corollary~\ref{cor:growth} are presented separately
from the Lean verification of the conjecture. The independent computation by
KoaOkano is recorded in the public problem notes \cite{notes}. The Lean proof
reuses dsquirrel's verified prime sieve, population counts and tables from the
proof of Colton's conjecture \cite{colton}. OpenAI Codex assisted with proof
development, formal verification and preparation of the manuscript.

\end{document}